\documentclass[a4paper,fleqn]{cas-sc}
\usepackage{amsthm}
\numberwithin{equation}{section}
\newtheorem{theorem}{Theorem}
\newtheorem{lemma}{Lemma}[section]
\newtheorem{corollary}[theorem]{Corollary}
\newtheorem{proposition}[theorem]{Proposition}
\newcommand{\EX}{\operatorname{EX}}
\newcommand{\SPEX}{\operatorname{SPEX}}
\newcommand{\ex}{\operatorname{ex}}
\newcommand{\spex}{\operatorname{spex}}
\newcommand{\F}{\mathcal F}
\newcommand{\Ico}{I^{12}}

\usepackage[numbers,sort&compress]{natbib}

\def\tsc#1{\csdef{#1}{\textsc{\lowercase{#1}}\xspace}}
\tsc{WGM}
\tsc{QE}
\tsc{EP}
\tsc{PMS}
\tsc{BEC}
\tsc{DE}
\begin{document}
\let\WriteBookmarks\relax
\def\floatpagepagefraction{1}
\def\textpagefraction{.001}
\shorttitle{Clique--Tur\'an joins}
\shortauthors{A.-H. Nokhodkar}

\title [mode = title]{Clique--Tur\'an Joins: Spectral Extremality and the Icosahedron Problem}

\author[1]{Amir Hossein Nokhodkar}
\cormark[1]
\ead{a.nokhodkar@kashanu.ac.ir}

\affiliation[1]{organization={Department of Pure Mathematics, Faculty of Mathematical Sciences, University of Kashan},
                city={Kashan},
                country={Iran}}

\cortext[cor1]{Corresponding author}

\begin{abstract}
Let $\F$ be a finite family of graphs with $\min_{F\in\F}\chi(F)=p+1\ge3$. We prove that if $K_k\vee T_p(n-k)$ is $\F$-free and edge-extremal for all sufficiently large $n$, then it is the unique spectral-extremal $\F$-free graph. No uniqueness assumption on the edge-extremal graph, and no matching or path-embedding hypothesis, is required. The proof combines spectral stability, a signed edit budget, a Schur-complement estimate, common-neighbour counting, and a balanced-completion lemma that yields both linear edit distance and exact rigidity. This gives the spectral counterpart of Simonovits's extremal theorem for the icosahedron, resolving the icosahedron case singled out as open by Fang et al. We also construct, for every $p\ge2$, a finite forbidden family for which the clique--Tur\'an join is edge-extremal but not uniquely edge-extremal, while remaining the unique spectral maximiser.

\end{abstract}


\maketitle

\section{Introduction}
For a finite family $\F$ of finite simple graphs, let $\ex(n,\F)$ and $\spex(n,\F)$ denote, respectively, the maximum number of edges and the maximum adjacency spectral radius of an $n$-vertex graph containing no member of $\F$ as a subgraph. Let $\EX(n,\F)$ and $\SPEX(n,\F)$ denote the corresponding families of maximisers, considered up to isomorphism. For a singleton family we write its member in place of the family. Write $T_p(m)$ for the balanced complete $p$-partite graph on $m$ vertices, and $G\vee J$ for the join of disjoint graphs $G,J$. Set $K_0$ to be the empty graph.

The classical problem is to determine the exact extremal number and the extremal graphs beyond the asymptotic density given by the Erd\H{o}s--Stone--Simonovits theorem. In the non-bipartite setting, Simonovits's stability and decomposition methods identify the exact extremal structure for many fixed forbidden graphs \cite{SimonovitsSym,SimonovitsLinear}. A particularly important construction is $K_{s-1}\vee T_p(n-s+1)$, denoted by $H(n,p,s)$ in Simonovits's survey \cite[Section 4]{SimonovitsSurvey}. The existence of such an edge-extremal graph and its uniqueness are distinct questions: the survey explicitly reports examples of nonuniqueness, without giving their construction there. Results on disjoint colour-critical graphs and on edge blow-ups illustrate the range of this classical construction \cite{SimonovitsSym,LiuBlowups,Yuan}.

The analogous spectral problem was developed systematically by Nikiforov; the spectral Tur\'an theorem for cliques and spectral stability are fundamental tools \cite{NikiforovBounds,NikiforovStability}. See \cite{LLFSurvey} for a broader survey. A central question, formulated in general by Liu and Ning \cite[Problem 1.1]{LiuNing}, is to determine the graphs for which spectral maximisers are also edge maximisers for all sufficiently large orders. Following Fang et al. \cite{FGKLZ}, call a finite family $\F$ spectral-consistent if $\SPEX(n,\F)\subseteq\EX(n,\F)$ for all sufficiently large $n$. Cioab\u{a}, Desai and Tait \cite{CDT} conjectured spectral consistency for a fixed forbidden graph whose edge extremal graphs are Tur\'an graphs plus a bounded number of edges. Wang, Kang and Xue \cite{WKX} proved the stronger assertion for a fixed graph $F$ whenever $\ex(n,F)=e(T_p(n))+O(1)$. Fang, Tait and Zhai \cite[Theorem 1.4]{FTZ} extended this to finite families of minimum chromatic number $p+1$ satisfying $\ex(n,\F)<e(T_p(n))+\lfloor n/(2p)\rfloor$ for sufficiently large $n$.

Byrne \cite{Byrne} studied the largest universal linear-excess coefficient $c(p)$ such that $\ex(n,\F)\le e(T_p(n))+(c(p)-\varepsilon)n$ guarantees spectral consistency for every fixed $0<\varepsilon<c(p)$, whereas larger coefficients cannot in general guarantee it. For $p\ge3$ he gave improved bounds and determined $c(p)$ exactly in many cases (for instance $3\le p\le10$), where $c(p)<1/p$; for $p=2$ he proved $c(2)\le1/3$ and conjectured equality. His counterexamples for $p\ge3$ also show that merely requiring every edge maximiser to contain $T_p(n)$ is insufficient in the linear-surplus regime (see Problem 2 in his preprint). Thus a hypothesis only on the edge count, even with this containment condition, cannot establish spectral consistency for all such families; more precise structural information can be essential. In a complementary direction, Byrne, Desai and Tait \cite[Theorem 1.1 and Corollary 1.3]{BDT} proved transfer results in the sparse regime $\ex(n,\F)=O(n)$, including uniqueness when a complete bipartite or a complete split graph of prescribed form is edge-extremal. Our setting is the dense regime, with quadratic extremal number and a fixed clique joined to a balanced multipartite graph. We also note a recent preprint of Wu and Lu \cite{WuLu}, which refutes a conjecture of Fang and Lin for the \emph{non-$r$-partite} variant of the problem, where extremality is taken only over $\F$-free graphs with chromatic number larger than $r$. This is a different extremal problem. For the unrestricted problem considered here, $F=K_1\vee\mu(K_3)$ is edge-colour-critical with $\chi(F)=5$. Simonovits's colour-critical theorem gives $\EX(n,F)=\{T_4(n)\}$ for all sufficiently large $n$ \cite[Theorem~1.9]{FGKLZ}, while Theorem~\ref{main} gives $\SPEX(n,F)=\{T_4(n)\}$. Hence the example does not conflict with our theorem.

Structural transfer theorems also arise from decomposition families. Zhang \cite{Zhang} established two spectral-skeleton theorems under path- and matching-type embedding conditions. For the icosahedron neither of Zhang's two skeleton theorems applies: the embedding hypothesis of his Theorem~1.5 fails, and so does the second embedding hypothesis of his Theorem~1.4 (see Section~5). Fang, Goryainov, Krotov, Lin and Zhai \cite[Definition 1.2 and Theorem 1.5]{FGKLZ} proved that every finite family with a matching-good decomposition family is spectral-consistent. Their condition requires a matching as a member of the decomposition family and an edge maximiser consisting of a prescribed bounded graph joined to a bounded edit of a Tur\'an graph. Their result accommodates bounded modifications not covered by the pure clique--Tur\'an form, but the matching condition excludes the icosahedron. Their Problem 6.1 asks whether the class $\mathcal D(n,p,\varphi)$ from \cite[Definition 2.1]{FGKLZ} intersects $\SPEX(n,\F)$ under a linear-forest hypothesis; they explicitly identify the spectral-extremal problem for the icosahedron as open in Section 6 of version 3 of their preprint. Our corollary below answers this question for the icosahedron, with $\varphi=2$, and determines the unique spectral maximiser.

There are exact results for particular classes with clique--Tur\'an extremal graphs, including disjoint cliques \cite{NWK}, disjoint colour-critical graphs \cite{LeiLi}, and certain edge blow-ups \cite{FangLin,Yuan,FGKLZ}. Recent work also investigates other spectral parameters for disjoint cliques or colour-critical graphs \cite{XuFan,BuWeiZeng,ZhengEtAl}. These results concern specified forbidden classes or different spectral parameters; the present theorem instead takes the existence of a classical edge maximiser of a prescribed form as its only structural input.

We establish a transfer principle based on a specific edge-extremal structure rather than a bound on the linear excess coefficient or a prescribed matching embedding.

\begin{theorem}\label{main}
Let $\F$ be a nonempty finite family of graphs with $\min_{F\in\F}\chi(F)=p+1\ge3$. Suppose that there is a fixed nonnegative integer $k$ such that, for all sufficiently large $n$,
\begin{equation}\label{hypothesis}
H_n:=K_k\vee T_p(n-k)\in\EX(n,\F).
\end{equation}
Then $\SPEX(n,\F)=\{H_n\}$ for all sufficiently large $n$.
\end{theorem}

The hypothesis does not require $\EX(n,\F)$ to be a singleton. Proposition~\ref{nonunique} below gives an explicit family for every $p\ge2$ in which this distinction matters. For $k>0$, the edge excess is $kn/p+O(1)$, outside the uniform numerical guarantees in \cite{FTZ,Byrne}. The theorem is not a generalisation of the full matching-goodness theorem, which also treats more general edge-extremal constructions; instead it removes that theorem's matching hypothesis in the pure clique--Tur\'an setting and gives spectral uniqueness even without edge uniqueness. The theorem applies, in particular, to the icosahedron $I^{12}$: Simonovits \cite{Simonovits} (see also \cite[Theorem 2.5]{SimonovitsSym}) established $\EX(n,\Ico)=\{K_2\vee T_3(n-2)\}$ for sufficiently large $n$.

\begin{corollary}\label{ico}
For all sufficiently large $n$, we have $\SPEX(n,\Ico)=\{K_2\vee T_3(n-2)\}$.
\end{corollary}

The proof proceeds by identifying the large degree excesses responsible for the spectral advantage of the clique--Tur\'an join. We first reduce to a linear edit distance from a complete multipartite graph. A Schur-complement estimate and a common-neighbour bound then force exactly $k$ almost-universal vertices. A balanced completion argument gives exact edge inequalities that make the final Rayleigh comparison strict. This avoids graph-specific embedding certificates in the rigidity step.

\section{Preliminaries and balanced completions}
Throughout this paper, put $\alpha=(p-1)/p$, $q=1/\alpha=p/(p-1)$ and $f=\max_{F\in\F}|V(F)|$. We write $A(G)$ for the adjacency matrix, $\rho(G)$ for its spectral radius, $N(v)$ and $d(v)$ for the neighbourhood and degree of $v$, and $d_U(v)=|N(v)\cap U|$. For disjoint sets $U,W$ we write $e_G(U,W)$ for the number of edges between them. The Euclidean norm and its induced operator norm are both denoted by $\|\cdot\|$, and $\|\cdot\|_F$ is the Frobenius norm. We use the positive unit Perron vector for a connected graph. All embeddings in this paper are non-induced.

We use two general results of Zhang \cite[Lemma 1.3 and Corollary 2.5]{Zhang}. First, for every $\theta>0$, every sufficiently large spectral maximiser is connected and has minimum degree greater than $(\alpha-\theta)n$. Second, for every $\varepsilon>0$ there is $\gamma>0$ such that every sufficiently large $\F$-free graph with spectral radius greater than $(\alpha-\gamma)n$ differs from a Tur\'an graph by at most $\varepsilon n^2$ edge edits. These results require only finiteness of the forbidden family and the stated minimum chromatic number; no path or matching embedding is needed for either result. The latter is a spectral stability statement in the tradition of \cite{NikiforovStability}.

By \eqref{hypothesis}, for all sufficiently large $n$,
\begin{equation}\label{edgeexp}
\ex(n,\F)=e(T_p(n-k))+k(n-k)+\binom{k}{2}
=\frac{\alpha n^2}{2}+\frac{k n}{p}+O(1).
\end{equation}
Every graph $K_k\vee K_{m_1,\ldots,m_p}$, with arbitrary nonnegative integer part sizes, is $\F$-free: it is a subgraph of a sufficiently large $H_N$.

\begin{lemma}\label{candidate}
The candidate satisfies $\rho(H_n)\ge\alpha n+k(q-\alpha)-O(n^{-1})$. Moreover, there is a fixed positive integer $L$ such that $\overline K_{k+1}\vee K_{L,\ldots,L}$ contains a member of $\F$ (with $p$ parts of size $L$ in the second factor).
\end{lemma}
\begin{proof}
Put $N=n-k$ and write the balanced part sizes as $N/p+\delta_i$, where $\sum_i\delta_i=0$ and $|\delta_i|\le1$. Use the Rayleigh test vector taking value $q$ on the $k$ clique vertices and value $1$ elsewhere. Its Rayleigh quotient is
\[
\frac{\alpha N^2-\sum_i\delta_i^2+2kqN+k(k-1)q^2}{N+kq^2}
=\alpha n+k(q-\alpha)+O(n^{-1}),
\]
using $\alpha q=1$. This also covers $k=0$. For the second assertion, on $n$ vertices the join $\overline K_{k+1}\vee T_p(n-k-1)$ has $\alpha n^2/2+(k+1)n/p+O(1)$ edges, exceeding \eqref{edgeexp} for all sufficiently large $n$. Take one such $n=k+1+pL$.
\end{proof}

\begin{lemma}\label{completion}
Let $G$ be $\F$-free and let $R,U_1,\ldots,U_p$ be pairwise disjoint vertex sets. Suppose that a nonnegative integer $B_0$ satisfies
$|U_i|>f(B_0+1)$ and $|U_i\setminus N(v)|\le B_0$ for all $v\in R\cup\bigcup_{j\ne i}U_j$.
Choose any $C_i\subseteq U_i$ and an integer $m\ge\max_i|C_i|$. Form a graph $J$ by retaining $G[R\cup\bigcup_i C_i]$ and adjoining $m-|C_i|$ new vertices to each part $C_i$. Add every edge from a new vertex to $R$ and to vertices of other parts, and no edge between a new vertex and its own part. Then $J$ is $\F$-free.
\end{lemma}
\begin{proof}
Suppose that $F\in\F$ embeds in $J$. Keep fixed the images of all vertices of $F$ mapped into retained vertices. Replace each image that is a new vertex of part $i$ by a vertex of $U_i$, choosing replacements successively and distinctly. Whenever a required adjacency from the new vertex is present in $J$, its other endpoint lies in $R$ or in a different part, since $J$ has no edges from a new vertex to its own part. For each such already mapped endpoint, at most $B_0$ vertices of $U_i$ are non-neighbours; over at most $f$ endpoints this excludes at most $fB_0$ vertices. At most $f$ further vertices are excluded to maintain injectivity. Since $|U_i|>f(B_0+1)$, a replacement exists. The replacements are chosen successively, so each required edge between two new images is preserved when the later endpoint is chosen. Extra edges created by replacement are harmless because embeddings are non-induced. All retained images are fixed before replacements; unused retained vertices may serve as replacements, since only injectivity on the copy of $F$ is required. This yields an embedding of $F$ in $G$, a contradiction.
\end{proof}

\section{Localisation to linear edit distance}
All asymptotics are along an arbitrary sequence of spectral maximisers $G\in\SPEX(n,\F)$ with $n\to\infty$. A quantity is $o(1)$ (respectively $o(n)$) if it tends to $0$ (respectively is $o(n)$) \emph{uniformly over all vertices of $G$}, and the constants $c,c',C,C_0$ depend only on $\F$ and the fixed integer $k$. Write $\lambda=\rho(G)$ and $x$ for the positive unit Perron vector. By Lemma~\ref{candidate} and Zhang's results, $G$ is connected for large $n$, $\delta(G)\ge(\alpha-o(1))n$, and $G$ differs from a Tur\'an graph by $o(n^2)$ edits.

Choose a maximum $p$-cut $V_1,\ldots,V_p$ of $G$. Set $n_i=|V_i|$ and $K=K_{n_1,\ldots,n_p}$ on the same vertex set. Define
\[
a=\sum_i e(G[V_i]),\qquad
b=\sum_{i<j}(n_i n_j-e_G(V_i,V_j)).
\]
The stability estimate and maximality of the cut yield $a=o(n^2)$ and $e(G)=\alpha n^2/2+o(n^2)$. Since $e(K)=e(G)-a+b\le\alpha n^2/2$, we have $b=o(n^2)$ and $e(K)=\alpha n^2/2+o(n^2)$. The identity $e(K)=\alpha n^2/2-\tfrac12\sum_i(n_i-n/p)^2$ gives $n_i=n/p+o(n)$. Furthermore, for $v\in V_i$,
\begin{equation}\label{cut}
d_{V_i}(v)\le d_{V_j}(v)\quad(j\in[p]),\qquad
\ell(v):=n-n_i-d(v)+d_{V_i}(v),
\end{equation}
where $\ell(v)$ is the number of missing cross neighbours. The first inequality follows by moving $v$ to another part.

\begin{lemma}\label{a}
$a=O(n)$.
\end{lemma}
\begin{proof}
Choose a fixed $0<\eta<1/(4pf)$ and let $W$ consist of vertices whose own-part degree is at least $\eta n$. Each $w\in W$ has at least $\eta n$ neighbours in every part by \eqref{cut}. Fix $L$ from Lemma~\ref{candidate}. The number of choices of $L$ neighbours of $w$ in each part is at least $c n^{pL}$ for some $c>0$ independent of $w,n$. At most $O(bn^{pL-2})=o(n^{pL})$ of these choices contain a missing cross pair, by a union bound. Hence each $w$ is a common neighbour of at least $c' n^{pL}$ complete cross configurations, for a fixed $c'>0$ and all sufficiently large $n$.

Every such configuration has at most $k$ common neighbours: $k+1$ of them, together with the configuration, would contain $\overline K_{k+1}\vee K_{L,\ldots,L}$ as a subgraph. Common neighbours lie outside the configuration. Counting incidences, and using that there are at most $n^{pL}$ configurations, gives $|W|c'n^{pL}\le k n^{pL}$, so $|W|=O(1)$.

Put $U_i=V_i\setminus W$. By \eqref{cut} and the minimum-degree bound, every vertex outside $W$ misses at most $(\eta+o(1))n$ cross neighbours. For any fixed $i$, apply Lemma~\ref{completion} with $R=\emptyset$, $C_i=U_i$, $C_j=\emptyset$ for $j\ne i$ and $m=|U_i|$. The size condition holds for large $n$ by our choice of $\eta$. The resulting $\F$-free graph is a balanced complete $p$-partite graph with the edges of $G[U_i]$ added in one part. Thus, by \eqref{edgeexp},
\[
e(G[U_i])\le \ex(pm,\F)-e(T_p(pm))=km+O(1)=O(n).
\]
Summing over $i$ and adding the at most $|W|n$ edges incident with $W$ proves the assertion.
\end{proof}

\begin{lemma}\label{b}
$b=O(n)$, and uniformly over all vertices,
\begin{equation}\label{weightsdegree}
\sqrt n\,x_v=q\,\frac{d(v)}n+o(1).
\end{equation}
\end{lemma}
\begin{proof}
Write $E=A(G)-A(K)$, so $\|E\|\le\|E\|_F=\sqrt{2(a+b)}=o(n)$. Let $\mu=\rho(K)$ and let $\mathbf u$ be its unit Perron vector. For any real vector $z$, put $s_i=\sum_{v\in V_i}z_v$ and $T=\sum_i s_i$. By Cauchy--Schwarz, $\sum_i s_i^2\ge T^2/p$ and $T^2\le n\|z\|^2$. Thus
\[
z^TA(K)z=T^2-\sum_i s_i^2\le\alpha T^2\le\alpha n\|z\|^2.
\]
This form is nonpositive on $\mathbf1^\perp$, hence $A(K)$ has at most one positive eigenvalue and is nonpositive on $\mathbf u^\perp$. The uniform Rayleigh vector gives $\mu\ge2e(K)/n=(\alpha-o(1))n$, while the displayed bound gives $\mu\le\alpha n$. By symmetry $\mathbf u$ is constant with value $u_i$ on $V_i$, and its equations are $(\mu+n_i)u_i=\sum_j n_j u_j$. Since $n_i=n/p+o(n)$, normalisation implies
\begin{equation}\label{flat}
u_v=(1+o(1))/\sqrt n\quad\text{uniformly}.
\end{equation}

The nonpositive remaining eigenvalues give $\lambda\le\mu(x^T\mathbf u)^2+\|E\|$. Together with Lemma~\ref{candidate}, this implies $x^T\mathbf u=1-o(1)$ and $\lambda=(\alpha+o(1))n$. Thus $\|x-n^{-1/2}\mathbf1\|=o(1)$. The eigenvector equation yields, uniformly,
\[
\left|\lambda x_v-d(v)/\sqrt n\right|
\le\sqrt{d(v)}\,\|x-n^{-1/2}\mathbf1\|=o(\sqrt n),
\]
which proves \eqref{weightsdegree}. In particular, the minimum-degree bound gives $\sqrt n\,x_v\ge 1-o(1)$, while $d(v)\le n-1$ gives $\sqrt n\,x_v\le q+o(1)$. The graph $K$ is $\F$-free by the chromatic number assumption, so $\lambda\ge\mu$. The Rayleigh identity gives
\[
0\le\lambda-\mu\le \frac{2(q+o(1))^2a}{n}-\frac{2(1-o(1))^2b}{n}.
\]
Lemma~\ref{a} now gives $b=O(n)$.
\end{proof}

\begin{lemma}\label{budget}
$a-b\le kn/p+o(n)$.
\end{lemma}
\begin{proof}
Put $m=\min_i n_i$ and independently choose uniform $m$-subsets of all $V_i$. Write $a',b'$ for the internal edges and missing cross pairs retained. Since $m/n_i=1-o(1)$ and $a=O(n)$, we have $\mathbb E a'=a-o(n)$; also $b'\le b$. By \eqref{edgeexp} the induced graph on $pm$ vertices satisfies $a'-b'\le\ex(pm,\F)-e(T_p(pm))=km+O(1)$. Taking expectations proves the assertion.
\end{proof}

For $v\in V_i$ set $t_v=[d(v)-(n-n_i)]/n$. Then, by \eqref{cut}, the minimum-degree bound and Lemmas~\ref{a} and \ref{b},
\begin{equation}\label{mass}
\sum_v t_v=2(a-b)/n,\quad \sum_v|t_v|=O(1),\quad
-o(1)\le t_v\le1/p+o(1).
\end{equation}
Indeed $nt_v=d_{V_i}(v)-\ell(v)$, and each edit is counted at both endpoints, so $\sum_vt_v=2(a-b)/n$ and $\sum_v|t_v|\le\frac1n\sum_v\bigl(d_{V_{i(v)}}(v)+\ell(v)\bigr)=2(a+b)/n=O(1)$. For $v\in V_i$ we have $t_v\le d_{V_i}(v)/n\le n_i/n=1/p+o(1)$. For the lower bound fix $\theta>0$; the minimum-degree bound $d(v)\ge(\alpha-\theta)n$ and $n-n_i=\alpha n+o(n)$ give
\[
\ell(v)=n-n_i-d(v)+d_{V_i}(v)\le\theta n+o(n)+d_{V_i}(v),
\]
hence $t_v\ge-\theta-o(1)$; since $\theta$ is arbitrary, $\min_vt_v\ge-o(1)$. In particular, $\sum_{t_v<0}t_v^2=o(1)$ and $\sum_v t_v^2=O(1)$.

\begin{lemma}\label{schur}
$\lambda\le\alpha n+\sum_v t_v+q\sum_v t_v^2+o(1)$.
\end{lemma}
\begin{proof}
Keep $K,E,\mu,\mathbf u$ as in Lemma~\ref{b}. Put $P=I-\mathbf u\mathbf u^T$, $C_\perp=P A(G)P|_{\mathbf u^\perp}$ and $z=PE\mathbf u$. The restriction of $A(K)$ to $\mathbf u^\perp$ is nonpositive, hence $\lambda_{\max}(C_\perp)\le\|E\|=O(\sqrt n)$. Writing $x=\beta \mathbf u+y$ with $y\perp \mathbf u$ and $\beta>0$, the projected equations are
$(\lambda-\mu-\mathbf u^TE\mathbf u)\beta=z^Ty$ and
$(\lambda I-C_\perp)y=\beta z$.
Since $\lambda=(\alpha+o(1))n$, the second operator is positive definite for large $n$. Substitution gives
\[
\lambda=\mu+\mathbf u^TE\mathbf u+z^T(\lambda I-C_\perp)^{-1}z
\le\mu+\mathbf u^TE\mathbf u+\frac{\|E\mathbf u\|^2}{\lambda-\|E\|}.
\]
By \eqref{flat} and $a+b=O(n)$, $\mathbf u^TE\mathbf u=2(a-b)/n+o(1)=\sum_v t_v+o(1)$. Write $\mathbf u=n^{-1/2}\mathbf1+r$ with $\|r\|_\infty=o(n^{-1/2})$. The row sum of $E$ at $v$ is $nt_v$, so $E\mathbf u=\sqrt n\,\mathbf t+Er$, where $\mathbf t=(t_v)_v$. If $\Delta_v^{\rm edit}$ is the number of edits incident with $v$, then
\[
\|Er\|^2\le\|r\|_\infty^2\sum_v(\Delta_v^{\rm edit})^2=o(n),
\qquad \sum_v(\Delta_v^{\rm edit})^2\le n\sum_v\Delta_v^{\rm edit}=2n(a+b).
\]
Consequently $\|E\mathbf u\|^2=n\sum_v t_v^2+o(n)$ by Cauchy--Schwarz and \eqref{mass}. Dividing by $\lambda-\|E\|=(\alpha+o(1))n$ and using $\mu\le\alpha n$ proves the lemma.
\end{proof}

\begin{lemma}\label{hubs}
There is a set $R$ of $k$ vertices such that $d(h)=n-o(n)$ uniformly for $h\in R$. All other vertices have own-part degree $o(n)$ and miss $o(n)$ cross neighbours, uniformly.
\end{lemma}
\begin{proof}
We first note that for any distinct $w_1,\ldots,w_{k+1}$, the sets $B_i=V_i\cap\bigcap_{j=1}^{k+1}N(w_j)$ satisfy
\begin{equation}\label{common}
\min_i|B_i|=o(n)
\end{equation}
uniformly over the choices. More explicitly, for every $\varepsilon>0$ and all sufficiently large $n$, every choice of $k+1$ distinct vertices satisfies $\min_i|B_i|<\varepsilon n$. Otherwise, along a subsequence all $B_i$ have linear size. Choosing $L$ vertices in each $B_i$ gives a complete cross configuration with positive probability, since the probability of a missing cross pair is $O(b/n^2)=o(1)$. It is disjoint from the $w_j$. Lemma~\ref{candidate} gives a forbidden embedding, a contradiction.

Fix $\epsilon>0$ and let $S=\{v:t_v\ge\epsilon\}$; by \eqref{mass}, $|S|\le C_0/\epsilon$, a bound independent of $n$. Independently select a uniform vertex $u_i$ of each $V_i$, and let $X$ count the vertices of $S$ adjacent to all $u_i$. Let $\delta>0$. By \eqref{common} (applied with $\delta$ in place of $\varepsilon$), for $n\ge n_0(\delta)$ every $(k+1)$-subset of $V(G)$ has $\min_i|B_i|<\delta n$. Hence, for every $(k+1)$-subset $Q$ of $S$, $\mathbb P(u_i\in B_i(Q)\ \forall i)\le\min_i|B_i(Q)|/n_i\le2p\delta$. Since $X\le k+|S|\mathbf 1_{\{X\ge k+1\}}$, and $X\ge k+1$ implies that at least one such set $Q$ is counted, the union bound gives
\[
\mathbb EX\le k+|S|\sum_{Q\in\binom{S}{k+1}}\mathbb P(u_i\in B_i(Q)\ \forall i)
\le k+|S|\binom{|S|}{k+1}\,2p\delta=k+C(\epsilon)\,\delta .
\]
We let first $n\to\infty$ and then $\delta\to0$: for every fixed $\epsilon$, $\mathbb EX\le k+o(1)$ as $n\to\infty$, where the $o(1)$ may depend on $\epsilon$. (The parameter $\epsilon$ is sent to $0$ only at the end of the argument.) With $p_i(w)=d_{V_i}(w)/n_i$, the union bound for complementary events gives
$\prod_i p_i(w)\ge\sum_i p_i(w)-(p-1)=pt_w+o(1)$,
where the error is uniform by balance: for $w\in V_j$, 
\[\sum_ip_i(w)=\sum_id_{V_i}(w)/n_i=(p/n)\,d(w)\,(1+o(1))=(p-1)+pt_w+o(1).\] Summing over $S$ yields
\begin{equation}\label{large}
p\sum_{w\in S}t_w\le \mathbb E X+o(1)\le k+o(1).
\end{equation}
If $C_0$ is a fixed bound on $\sum_v|t_v|$, then \eqref{mass} gives
\[
\sum_v t_v^2\le(1/p+o(1))\sum_{w\in S}t_w+C_0\epsilon+o(1)
\le k/p^2+C_0\epsilon+o(1).
\]
Take $\limsup$ for fixed $\epsilon$, then let $\epsilon\downarrow0$. Conversely, Lemmas~\ref{candidate}, \ref{budget} and \ref{schur} give
$k(q-\alpha)\le 2k/p+q\sum_v t_v^2+o(1)$.
Since $q-\alpha=2/p+q/p^2$, we obtain
\begin{equation}\label{squares}
\sum_v t_v^2=k/p^2+o(1).
\end{equation}

For $k\ge1$, let $t_{(1)}\ge\cdots\ge t_{(n)}$ be the sorted terms. Suppose that $t_{(k)}\le 1/p-\delta$ along a subsequence for some $0<\delta<1/p$. Choose fixed $0<\epsilon<1/p-\delta$. There are at most $k-1$ terms above $1/p-\delta$. Their total is at most $(k-1)(1/p+o(1))$. We use three estimates. For $v\in S$ with $t_v>1/p-\delta$ we have $t_v^2\le(1/p-\delta)t_v+(\delta+o(1))/p$, because $t_v\le1/p+o(1)$; for every other $v\in S$, $t_v^2\le(1/p-\delta)t_v$; and $\sum_{v\notin S}t_v^2\le\epsilon\sum_v|t_v|\le C_0\epsilon$. Therefore \eqref{large} gives
\begin{align*}
\sum_v t_v^2
\le (1/p-\delta)\sum_{v\in S}t_v
 +(\delta+o(1))\frac{k-1}{p}+C_0\epsilon+o(1)\le k/p^2-\delta/p+C_0\epsilon+o(1).
\end{align*}
Choosing $\epsilon$ sufficiently small contradicts \eqref{squares}. Thus the largest $k$ terms are $1/p+o(1)$. Their vertices form $R$, and have degree $n-o(n)$. For $k=0$ take $R=\emptyset$; in this case \eqref{squares} states that the total squared excess is $o(1)$.

If a vertex $v\notin R$ has at least $\epsilon n$ neighbours in each part along a subsequence, intersecting these neighbourhoods with those of all $k$ almost-universal vertices leaves linear size in every part, contrary to \eqref{common} for $R\cup\{v\}$. This proves uniformly that $\min_i d_{V_i}(v)=o(n)$. The maximum-cut property in \eqref{cut} gives $d_{V_i}(v)=o(n)$ for $v\in V_i\setminus R$. By \eqref{mass}, $t_v\ge-o(1)$, and therefore $0\le \ell(v)=d_{V_i}(v)-nt_v\le d_{V_i}(v)+\max\{0,-nt_v\}=o(n)$, uniformly for $v\notin R$.
\end{proof}

Let $U_i=V_i\setminus R$ and $m_i=|U_i|$. The preceding lemma, the minimum-degree bound and \eqref{weightsdegree} imply uniformly
\begin{equation}\label{finalweights}
\sqrt n\,x_v=1+o(1)\quad(v\notin R),\qquad
\sqrt n\,x_h=q+o(1)\quad(h\in R).
\end{equation}
Indeed $d(v)=\alpha n+o(n)$ for ordinary vertices. Every ordinary vertex misses $o(n)$ cross neighbours and every hub misses $o(n)$ neighbours in the entire graph, so Lemma~\ref{completion} applies to $R,U_1,\ldots,U_p$ for large $n$ with $B_0$ the integer maximum of the relevant missing-neighbour counts, which is $o(n)$. Since each $m_i=n/p+o(n)$ and $f$ is fixed, the size condition of that lemma holds.

\section{Exact rigidity and proof of Theorem~\ref{main}}
Define $e_i=e(G[U_i])$ and $e_{\mathrm{int}}=\sum_i e_i$. Let $M_i$ count missing pairs between $R$ and $U_i$, $M=\sum_i M_i$, $D=\binom{k}{2}-e(G[R])$, and let $C$ count missing cross pairs between distinct ordinary parts.

\begin{lemma}\label{rigidity}
For all sufficiently large $n$ along the sequence,
\begin{equation}\label{ineqs}
e_i\le M_i+D\quad(i\in[p]),\qquad e_{\mathrm{int}}\le M+D+C.
\end{equation}
In particular $e_{\mathrm{int}}\le M+pD$.
\end{lemma}
\begin{proof}
Throughout this proof the hypotheses of Lemma~\ref{completion} hold for $R,U_1,\dots,U_p$ with 
\[B_0:=\max\{|U_i\setminus N(v)|:i\in[p],\ v\in R\cup\bigcup_{j\ne i}U_j\}=o(n),\] by Lemma~\ref{hubs} and the minimum-degree bound; since $m_i=n/p+o(n)$ and $f$ is fixed, $m_i>f(B_0+1)$ for large $n$. For a fixed $i$, use Lemma~\ref{completion} with $C_i=U_i$, $C_j=\emptyset$ for $j\ne i$ and common part size $m=m_i$, retaining $R$. The completed graph is $\F$-free and has $k+pm$ vertices. Relative to $H_{k+pm}$, its exact edge difference is $e_i-M_i-D$. By \eqref{hypothesis}, this cannot be positive, which gives the first inequality.

For the second inequality, apply Lemma~\ref{completion} with $C_i=U_i$ for every $i$, and $m=\max_i m_i$. Retain all original vertices and pad the parts to equal sizes. The exact edge difference from $H_{k+pm}$ is $e_{\mathrm{int}}-M-D-C$. Again \eqref{hypothesis} makes it nonpositive. Both auxiliary orders tend to infinity. Summation gives the last assertion.
\end{proof}

\begin{proof}[Proof of Theorem~\ref{main}]
On the same vertex set form $G^*=K_k\vee K_{m_1,\ldots,m_p}$ with clique $R$. It is $\F$-free as noted after \eqref{edgeexp}. Passing from $G$ to $G^*$ deletes $e_{\mathrm{int}}$ ordinary internal edges and adds precisely the $M+D+C$ missing edges counted above.

Suppose $J:=M+D>0$. By Lemma~\ref{rigidity}, $e_{\mathrm{int}}\le pJ$. Let $C'=\min(C,e_{\mathrm{int}})$. Then $e_{\mathrm{int}}\le J+C'$: if $C<e_{\mathrm{int}}$ use the second inequality of \eqref{ineqs}, and otherwise this is immediate. Moreover, $M,D,e_{\mathrm{int}},C'=O(J)$ with uniform constants. For the Rayleigh comparison, count only $C'$ of the gained ordinary cross edges. By \eqref{finalweights}, each of the $M$ missing hub--ordinary pairs, the $D$ missing hub--hub pairs, the $C'$ counted ordinary cross pairs and the $e_{\mathrm{int}}$ internal edges has $n\,x_ux_v$ equal to $q+o(1)$, $q^2+o(1)$, $1+o(1)$ and $1+o(1)$ respectively; hence the total error in the comparison below is $o(1)\cdot(M+D+C'+e_{\mathrm{int}})=o(J)$. We obtain
\begin{align*}
\frac n2 x^T(A(G^*)-A(G))x
&\ge (q-o(1))M+(q^2-o(1))D
+(1-o(1))C'-(1+o(1))e_{\mathrm{int}}\\
&\ge (q-1)M+(q^2-1)D-o(J)>0
\end{align*}
for sufficiently large $n$, since $q>1$ and the errors are uniform. This contradicts spectral maximality. Thus $M=D=0$. The first inequality of \eqref{ineqs} now gives $e_{\mathrm{int}}=0$. If $C>0$, adding the missing cross edges strictly increases the Rayleigh quotient because $x$ is positive. Consequently $C=0$ and $G=G^*$.

It remains to balance the ordinary part sizes. The graph $G^*$ is complete multipartite, with $k$ singleton parts and $p$ parts of sizes $m_i$. Its Perron root $\lambda^*>0$ satisfies
\begin{equation}\label{root}
\frac{k}{\lambda^*+1}+\sum_{i=1}^p\frac{m_i}{\lambda^*+m_i}=1.
\end{equation}
This follows by writing the eigenvector equation for the constant weight on each part and dividing by the total sum of the Perron coordinates. It also covers $k=0$. The left-hand side is strictly decreasing in the positive spectral variable. For fixed $\lambda^*>0$, the function $m\mapsto m/(\lambda^*+m)$ is strictly concave. If $m_i\ge m_j+2$, transferring one vertex from part $i$ to part $j$ strictly increases the left side of \eqref{root} at $\lambda^*$, and hence strictly increases the Perron root. The transferred join is still $\F$-free, a contradiction. Thus $|m_i-m_j|\le1$ for every $i,j$ and $G\cong H_n$.

If the theorem failed for arbitrarily large orders, there would exist a sequence of maximisers not isomorphic to $H_n$ with $n\to\infty$. All the preceding arguments hold along that sequence and force the desired isomorphism for its sufficiently large members, a contradiction. This proves the theorem.
\end{proof}

\section{Applications and the extremal spectral value}
Theorem~\ref{main} yields Corollary~\ref{ico} immediately from Simonovits's edge theorem. For clarity, each vertex of $I^{12}$ has six non-neighbours other than itself, inducing a wheel with rim $C_5$, which has independence number two. Hence the independence number of $I^{12}$ is at most three. The graph is planar and therefore admits a four-colouring; this also shows that its independence number is at least three. Three independent sets cannot cover its twelve vertices, so $\chi(I^{12})=4$. Any embedding of $I^{12}$ into $K_2\vee K_{m_1,m_2,m_3}$ would place at most two vertices in the $K_2$ factor and at most $\alpha(I^{12})=3$ vertices in each of the three independent parts. Thus at most eleven vertices could be embedded, so $K_2\vee K_{m_1,m_2,m_3}$ is $I^{12}$-free.

Moreover, no five vertices of $I^{12}$ induce a graph of maximum degree at most one. Such a set would have an isolated vertex, and the other four vertices would lie in its wheel of non-neighbours. If the centre belongs to these four vertices, it has degree three there; otherwise four vertices of the rim induce a $P_4$. Both cases are impossible. Consequently, if a matching $M$ belonged to the decomposition family $\mathcal M(I^{12})$, by the definition of the decomposition family \cite[Definition~1.1]{FGKLZ}, there would be an embedding of $I^{12}$ into $(M\cup E_t)\vee T_2(2t)$ for some $t$, where $E_t$ is the empty graph on $t$ vertices. The first factor has maximum degree at most one, so it can accommodate at most four vertices of $I^{12}$; each of the two independent classes of $T_2(2t)$ can accommodate at most three, by the independence-number bound above. This accounts for at most ten vertices, a contradiction. Thus $\mathcal M(I^{12})$ contains no matching, and the matching-goodness theorem of \cite[Definition 1.2 and Theorem 1.5]{FGKLZ} does not apply. Simonovits explicitly identifies $P_6$ and $2K_3$ as members of the decomposition family of the icosahedron in Example~(c) of Section~4.1 \cite[Section~4.1]{SimonovitsSurvey}; consistently, FGKLZ themselves list $I^{12}$ as a linear-forest/no-matching example in their discussion of Problem 6.1 \cite[Section 6]{FGKLZ}.

Zhang's skeleton theorems do not apply to $I^{12}$ either; here $t=12$ and $r=3$. Theorem~1.5 of \cite{Zhang} would require $I^{12}\subseteq 12K_2\vee T(24,2)$, but the $12K_2$ factor accommodates at most four vertices of $I^{12}$ and each independent class of $T(24,2)$ at most three, i.e. at most ten vertices in total. Theorem~1.4 requires, besides $I^{12}\subseteq P_{12}\vee T(24,2)$, also $I^{12}\subseteq 12K_2\vee12K_2\vee T(12,1)$, where $T(12,1)=\overline{K_{12}}$ is edgeless in Zhang's convention. The first inclusion holds: use the standard labelling with poles $x,y$, 5-cycles $a_0a_1\cdots a_4a_0$ and $b_0b_1\cdots b_4b_0$, and cross-edges $a_ib_i,a_ib_{i-1}$ (indices modulo $5$), where $x$ is adjacent to all $a_i$ and $y$ to all $b_i$. With this labelling, $b_3,y,b_0,a_0,x,a_2$ induce a $P_6$, and $\{b_1,a_3,b_4\}$ and $\{a_1,b_2,a_4\}$ are independent triples; these pieces give the required embedding. The second inclusion fails: the two matching factors take at most four vertices each and the independent factor at most three, i.e. at most $11<12$ vertices.

Finally, $K_2\vee T_3(n-2)$ belongs to the class $\mathcal D(n,3,2)$ of \cite[Definition 2.1]{FGKLZ}: remove its two clique vertices, take each of the three independent parts as a disjoint union of singleton copies of $K_1$ (these copies are symmetric because every ordinary vertex is adjacent to both removed clique vertices), and note that the part sizes differ from $n/3$ by less than $2$. Therefore Corollary~\ref{ico} answers FGKLZ Problem 6.1 for the icosahedron with $\varphi=2$, and gives the stronger conclusion of a unique spectral maximiser. The proof of Theorem~\ref{main} itself does not require either of Zhang's embedding certificates.

\begin{corollary}\label{known}
Let $D^{20}$ and $P^{10}$ denote the dodecahedron and Petersen graphs, respectively. For all sufficiently large $n$,
\[
\SPEX(n,D^{20})=\{K_5\vee T_2(n-5)\},\qquad
\SPEX(n,P^{10})=\{K_2\vee T_2(n-2)\}.
\]
\end{corollary}
\begin{proof}
Both graphs have chromatic number three. Apply Simonovits's edge-extremal results \cite{SimonovitsSym,SimonovitsLinear}, also recorded in \cite[Theorem 1.9]{FGKLZ}, and Theorem~\ref{main} with $(p,k)=(2,5)$ and $(2,2)$, respectively. These spectral conclusions were already obtained in \cite[Corollary 1.12]{FGKLZ}; here they are recovered by the general transfer theorem.
\end{proof}

The theorem likewise recovers the known spectral results for disjoint cliques and disjoint colour-critical graphs \cite{NWK,LeiLi}, using the classical edge results of Simonovits \cite{SimonovitsSym}, and for generalised colour-critical families having the classical extremal structure \eqref{hypothesis}; see \cite{SimonovitsLinear,FGKLZ}. Unlike the matching-goodness result, Theorem~\ref{main} uses the classical extremal structure as its input.

For completeness, write $n-k=pm+r$ with $0\le r<p$. The exact extremal spectral radius is the unique positive root of
\begin{equation}\label{exact}
\frac{k}{\lambda+1}+(p-r)\frac{m}{\lambda+m}+r\frac{m+1}{\lambda+m+1}=1
\end{equation}
for sufficiently large $n$. Moreover,
\begin{equation}\label{expansion}
\spex(n,\F)=\frac{p-1}{p}n+
\frac{k(2p-1)}{p(p-1)}+O(n^{-1}).
\end{equation}
To see the error term, put $L_n=\alpha n+k(q-\alpha)$ and $\bar m=(n-k)/p$. At $\lambda=L_n$, replacing the balanced sizes by $\bar m$ in \eqref{root} changes its left side by $O(n^{-2})$, by Taylor expansion and cancellation of the linear deviations. Also
\[
\frac{p\bar m}{L_n+\bar m}=\frac{n-k}{n+k(q-1)}
=1-\frac{kq}{n}+O(n^{-2}),\qquad
\frac{k}{L_n+1}=\frac{kq}{n}+O(n^{-2}).
\]
The root is $(\alpha+o(1))n$ by the preceding proof. The derivative of the left side of \eqref{root} has magnitude $\Theta(n^{-1})$ between the root and $L_n$, since $m_i=\Theta(n)$. The mean value theorem proves \eqref{expansion}.

For the icosahedron, \eqref{expansion} gives $\spex(n,I^{12})=2n/3+5/3+O(n^{-1})$. If $n=3m+2$ is sufficiently large, solving \eqref{exact} yields
\[
\spex(n,I^{12})=\frac{2m+1+\sqrt{4m^2+20m+1}}{2}.
\]

\section{A family with nonunique edge extremisers}
Simonovits asked whether a clique--Tur\'an graph can be edge-extremal without being the unique edge-extremal graph \cite[Problem 1.8]{SimonovitsLinear}, and later reported an affirmative answer without supplying the examples in the survey \cite[Section 4]{SimonovitsSurvey}. The following explicit construction illustrates why the existence-only hypothesis of Theorem~\ref{main} is meaningful. We do not assert priority for the construction.

For $p\ge2$, let $B_p=K_1\vee(2K_p)$, the graph formed by two $(p+1)$-cliques with exactly one common vertex, and define
\[
\mathcal A_p=\{K_{p+2},\ 3K_{p+1},\ 2B_p\},
\]
where a coefficient denotes vertex-disjoint union. The minimum chromatic number of $\mathcal A_p$ is $p+1$.

\begin{proposition}\label{nonunique}
For every fixed $p\ge2$ and all sufficiently large $n$, $K_1\vee T_p(n-1)$ belongs to $\EX(n,\mathcal A_p)$, which contains at least two nonisomorphic graphs. Nevertheless,
$\SPEX(n,\mathcal A_p)=\{K_1\vee T_p(n-1)\}$.
\end{proposition}
\begin{proof}
Write $H_n=K_1\vee T_p(n-1)$ in this proof only, with universal vertex $h$. Choose two vertices $u,v$ in the same ordinary part of $H_n$ and form $J_n=H_n-hu+uv$. Both graphs have $e(H_n)$ edges. In $J_n$, the part containing $u,v$, together with $h$, induces a tree obtained from a star by extending one of its leaves by one edge, and the other $p-1$ parts are independent. Hence $J_n$ is $K_{p+2}$-free. Every $(p+1)$-clique avoiding $h$ contains both $u$ and $v$: in $J_n-h$, the only edge within any ordinary part is $uv$, so a clique of order $p+1$ must use $u,v$ and one vertex from each other part. Since all cliques containing $h$ intersect at $h$, at most one of three pairwise vertex-disjoint $(p+1)$-cliques could contain $h$; the other two would both contain $u,v$, a contradiction. Nor can there be a copy of $B_p$ avoiding $h$: its two constituent $(p+1)$-cliques would both contain $u,v$, although they are required to meet only at the centre. Hence every copy of $B_p$ in $J_n$ contains $h$, so $J_n$ has no two vertex-disjoint copies of $B_p$. This proves that $J_n$ is $\mathcal A_p$-free. The graph $H_n$ is also $\mathcal A_p$-free: $\omega(H_n)=p+1$, so it contains no $K_{p+2}$. Moreover, every $(p+1)$-clique contains $h$, so it contains no $3K_{p+1}$, and every copy of $B_p$ contains $h$, so it contains no $2B_p$. For large $n$, $J_n$ has no universal vertex, whereas $H_n$ has one, so they are not isomorphic.

It remains to show that $e(H_n)$ is the extremal number. Suppose to the contrary that there exist $\mathcal A_p$-free graphs of arbitrarily large orders with more edges than $H_n$. Write $g(m)=e(H_m)$, so
\[
g(m)=\frac{\alpha m^2}{2}+\frac{m}{p}+O(1),\qquad
 g(m)-g(m-1)=\alpha m+O(1),
\]
where $\alpha=(p-1)/p$. Fix $\eta=1/(100p^2)$. Starting with each counterexample of order $N$, successively delete a vertex of degree less than $(\alpha-\eta)m$ at the current order $m$. The edge surplus over $g(m)$ remains positive and increases by at least $\eta m-O(1)$ at each deletion. This process must stop before reaching $\lfloor N/2\rfloor$: otherwise its surplus would be $\Omega(N^2)=\Omega(m^2)$. But any remaining graph $G$ of order $m$ with at least $g(m)$ edges has $\rho(G)\ge2g(m)/m=\alpha m+2/p+O(m^{-1})$. For every fixed $\varepsilon>0$, Zhang's spectral stability result \cite[Corollary 2.5]{Zhang} then places $G$ within $\varepsilon m^2$ edge edits of $T_p(m)$ for all sufficiently large $m$. Letting $\varepsilon\downarrow0$ along the sequence gives $e(G)=e(T_p(m))+o(m^2)=\alpha m^2/2+o(m^2)$, contradicting the $\Omega(m^2)$ surplus over $g(m)$. Consequently, along a sequence of orders $n\to\infty$ we obtain counterexamples $G$ satisfying
\[
 e(G)>g(n),\qquad \delta(G)\ge(\alpha-\eta)n.
\]
Stability applies again. Choose a maximum $p$-cut $V_1,\ldots,V_p$ and define $a=\sum_i e(G[V_i])$ and $b=\sum_{i<j}(|V_i||V_j|-e_G(V_i,V_j))$. By stability and maximality of the cut, $|V_i|=n/p+o(n)$ and $a,b=o(n^2)$; moreover, each vertex has no more neighbours in its own part than in any other part. Since $e(K_{|V_1|,\ldots,|V_p|})\le\alpha n^2/2$, we have
\begin{equation}\label{ex:surplus}
a-b\ge n/p-O(1).
\end{equation}

Let $W$ be the set of vertices with at least $\eta n$ own-part neighbours. Each $w\in W$ has at least $\eta n$ neighbours in every part. Choose two of its neighbours in each part, avoiding any prescribed bounded set, so that all cross pairs between the chosen vertices are edges. This is possible because the number of choices is $\Omega(n^{2p})$, while the number containing a missing cross pair is $O(bn^{2p-2})=o(n^{2p})$. Together with $w$, these vertices contain a copy of $B_p$ centred at $w$. In particular two distinct vertices of $W$ would yield disjoint copies of $B_p$, by avoiding the other centre and then the first copy. Hence $|W|\le1$.

A vertex outside $W$ misses at most $(2\eta+o(1))n$ neighbours in the other parts in total, by the minimum-degree condition and balance. Any prescribed ordinary internal edge (an edge with both endpoints outside $W$) can therefore be extended to a $(p+1)$-clique by greedily selecting one ordinary vertex in each other part. The choices can avoid any bounded set. At each greedy choice, at most $3(p+1)(2\eta+o(1))n+O(1)<n/(2p)$ candidates are excluded for all sufficiently large $n$, while every part has $n/p+o(n)$ vertices. The same bound permits constructing up to three extensions with pairwise disjoint new vertices, by avoiding all previously selected vertices and all other prescribed endpoints (while retaining a common prescribed endpoint when two internal edges share one). Additional edges between different extensions do not matter, since all embeddings are non-induced.

If $W=\emptyset$, three pairwise vertex-disjoint internal edges would yield three disjoint $(p+1)$-cliques. Thus the graph of internal edges has matching number at most two. The endpoints of a maximal matching cover all internal edges, and each vertex has internal degree less than $\eta n$. It follows that $a\le4\eta n$, contradicting \eqref{ex:surplus}.

We therefore have $W=\{w\}$. If there are two distinct ordinary internal edges sharing an endpoint, they yield a copy of $B_p$ avoiding $w$, and we can then find a disjoint copy centred at $w$ as above. If the two ordinary internal edges are disjoint, they yield two disjoint $(p+1)$-cliques avoiding $w$, and the same common-neighbour construction at $w$ supplies a third $(p+1)$-clique containing $w$ and avoiding the first two cliques. Both possibilities contradict the forbidden family. Consequently there is at most one ordinary internal edge; denote their number by $e_0\le1$.

Now $a=d_{V_i}(w)+e_0$ if $w\in V_i$. Equation~\eqref{ex:surplus} implies $d_{V_i}(w)\ge n/p-O(1)$, and the maximum-cut property gives the same lower bound in every part. Thus $d(w)=n-o(n)$. If $e_0=1$ and both endpoints of the ordinary internal edge are adjacent to $w$, extend the edge together with $w$ to a $K_{p+2}$: take one ordinary vertex from every part other than the part containing the edge, choosing a neighbour of $w$ if this includes the part containing $w$. Indeed the ordinary vertices miss at most $(2\eta+o(1))n$ cross neighbours and $w$ misses $o(n)$ neighbours in total, so the greedy choices are possible. This is forbidden. Therefore, if $M$ denotes the number of missing edges from $w$ to the ordinary vertices, $M\ge e_0$.

Put $U_i=V_i\setminus\{w\}$ and let $C$ be the number of missing cross pairs among these ordinary parts. Counting edges relative to the complete join gives
\[
 e(G)=e(K_1\vee K_{|U_1|,\ldots,|U_p|})+e_0-M-C
 \le e(H_n),
\]
where the last inequality follows by balancing the ordinary parts to maximise the number of cross pairs. This contradicts the choice of the counterexamples, proving the edge-extremal assertion. The spectral assertion is now immediate from Theorem~\ref{main} with $k=1$.
\end{proof}

For $p=2$, this yields the particularly small forbidden family $\{K_4,3K_3,2(K_1\vee2K_2)\}$. For $p=3$, it gives $\{K_5,3K_4,2(K_1\vee2K_3)\}$. These examples distinguish the existence of a clique--Tur\'an edge maximiser from its uniqueness. They are not needed to establish that our theorem goes beyond the matching hypothesis: the icosahedron provides that distinction. The arguments are asymptotic and do not yield an explicit numerical threshold for $n$.

\section*{Funding}
No specific funding was received for this research.

\section*{Data availability}
No datasets were generated or analysed during the current study.

\section*{Declaration of competing interest}
The author declares no competing interests.

\section*{Declaration of generative AI and AI-assisted technologies in the manuscript preparation process}
During the preparation of this work the author used Claude (Anthropic) to check the proofs step by step, to check the bibliography against the literature, and to edit the \LaTeX{} source. After using this tool, the author reviewed and edited the content as needed and takes full responsibility for the content of the published article.

\end{document}